\documentclass[twoside,11pt]{amsart}

\usepackage[english]{babel}
\usepackage{url}
\usepackage[colorinlistoftodos]{todonotes}
\usepackage{amsmath,amsthm}
\usepackage{amstext, amsfonts}
\usepackage{amssymb}
\usepackage{tikz-cd}
\usepackage{enumerate}
\usepackage[colorlinks=true,linkcolor=blue,citecolor=blue,urlcolor=blue]{hyperref}
\usepackage{cleveref}

\newtheorem{thmI}{Theorem}

\numberwithin{equation}{section}
\newtheorem{thm}[equation]{Theorem}

\newtheorem{prop}[equation]{Proposition}
\newtheorem{cor}[equation]{Corollary}
\newtheorem{lem}[equation]{Lemma}

\theoremstyle{definition}

\renewcommand{\dim}{\operatorname{\mathsf{dim}}}
\renewcommand{\deg}{\operatorname{\mathsf{deg}}}
\renewcommand{\bmod}{\operatorname{\,\,\mathsf{mod}}\,\,}
\newcommand\ind{\operatorname{\mathsf{ind}}}

\newcommand\id{\operatorname{\mathsf{id}}}

\newcommand\Nrd{\operatorname{\mathsf{Nrd}}}

\newcommand\disc{\operatorname{\mathsf{disc}}}

\newcommand\hh{\operatorname{\mathbb{H}}}
\newcommand{\car}{\mathsf{char}}
\newcommand{\can}{\operatorname{\mathsf{can}}}

\newcommand{\vf}{\varphi}
\newcommand{\mg}[1]{{#1}^{\times}}
\newcommand{\sq}[1]{{#1}^{\times 2}}
\newcommand{\scg}[1]{\mg{#1}/\sq{#1}}
\newcommand{\s}{\sigma}
\newcommand{\nat}{\mathbb{N}}

\newcommand{\la}{\langle}
\newcommand{\ra}{\rangle}
\newcommand{\lla}{\la\!\la}
\newcommand{\rra}{\ra\!\ra}

\renewcommand{\leq}{\leqslant}
\renewcommand{\geq}{\geqslant}

\newcommand\ad{\operatorname{\mathsf{ad}}}

\newcommand{\I}{\mathsf{I}}

\newcommand{\mc}{\mathcal}
\newcommand{\N}{\mathsf{N}}

\newcommand{\Sim}{{\bf\mathsf{Sim}}}
\newcommand{\PSim}{{\bf\mathsf{PSim}}}
\newcommand{\G}{\mathsf{G}}

\newcommand{\C}{\mathsf{C}}
\newcommand{\Hyp}{\mathsf{Hyp}}
\newcommand{\matr}[1]{\mathbb{M}_{#1}}
\newcommand{\ovl}{\overline}

\newcommand{\Cl}{\mathsf{C}}

\newcommand{\zz}{\mathbb{Z}}

\newcommand{\wt}{\widetilde}

\renewcommand{\det}{\operatorname{\mathsf{det}}}
\renewcommand{\setminus}{\smallsetminus}

\title[Constructing non-$R$-trivial proper projective similitudes]{Constructing non-$R$-trivial proper projective similitudes in low transcendence degree}

\date{30 November 2026}

\author{Karim Johannes Becher}
\author{Remi Rasson}

\address{University of Antwerp, Department of Mathematics, Antwerp, Belgium.}
\email{karimjohannes.becher@uantwerpen.be}
\email{remi.rasson@uantwerpen.be}

\begin{document}

\begin{abstract}
For the group of proper projective similitudes of an algebra with  involution over a field of characteristic different from $2$, Merkurjev identified the obstruction to $R$-triviality in basic algebraic terms.
The obstruction is given by a proper similitude whose multiplier cannot be expressed as a product of a square and norms from finite extensions where the involution becomes hyperbolic.
We refine the construction of such elements to obtain them in an extension of transcendence degree~$2$.
We then use the same method to obtain a new explicit construction for field extensions that make a certain quotient of norm groups for an arbitrary triquadratic field extension  nontrivial.

\medskip\noindent
{\sc Keywords:} 
Classical semisimple adjoint algebraic group, stably rational, $R$-equiva\-lence, quadratic form, adjoint algebra with involution, orthogonal, projective similitude, hyperbolic

\medskip\noindent
{\sc Classification (MSC 2020):} 11E04, % Quadratic forms over general fields 
11E57, % Classical groups
11E81, % Algebraic theory of quadratic forms; Witt groups and rings
14E08, % Rationality questions in algebraic geometry
20G15 % Linear algebraic groups over arbitrary fields
\end{abstract}

\maketitle

\section{Introduction}

The concept of $R$-equivalence  was introduced by Y.~Manin around 1972 
for algebraic varieties (see \cite[Chapter II, \S$14$]{Man86}) and soon afterwards applied to  linear algebraic groups by J.-L.~Colliot-Thélène and J.-J.~Sansuc \cite{CTS77}.
For an algebraic group $G$ defined over a field $K$, 
a rational point $x \in G(K)$ is called \textit{$R$-trivial} if 
there exists a rational map $\mathbb{A}^1_K \dashrightarrow G$ defined over $K$ such that $0\mapsto 1_G$ and $1\mapsto x$, and two rational points $x,y\in G(K)$ are said to be \textit{$R$-equivalent} if $x^{-1}y$ is $R$-trivial.
The $R$-trivial points form a normal subgroup of $G(K)$, denoted $RG(K)$. 
The resulting quotient group $G(K)/R = G(K)/RG(K)$ provides a fundamental birational invariant of the group. 
If the underlying variety of $G$ is rational (or stably rational), then $G(L)/R$ is trivial for every field extension $L/K$.

Another necessary condition for rationality of a more topological nature was highlighted by V.~Platonov.
Consider a smooth algebraic variety $X$ (e.g.\ an algebraic group) over the field $K$, a field extension $F/K$ and a valuation $v$ on $F$. The $v$-adic topology on the completion $F^v$ induces a topology on $X(F^v)$, the set of $F^v$-rational points of $X$. 
If $X$ is rational, then the set of $F$-rational points $X(F)$ is dense in $X(F^v)$.

As observed recently by C.~Biswas \cite{Bis26}, for a connected reductive linear algebraic group $G$ over $K$, the two necessary conditions for rationality of $G$ which result from the above discussion are closely related. 
Given a finitely generated separable field extension $E/K$ of transcendence degree $n$ such that $G(K)/R\to G(E)/R$ is not surjective, one obtains a discrete valuation $v$ on the  rational function field in $n+1$ variables $F=K(t_0,\ldots,t_n)$  for  which $G(F)$ is not dense in $G(F^v)$.

In the present article, we continue the study of $R$-equivalence for absolutely simple classical linear algebraic groups of adjoint type.
By Weil's classification, these are given as the groups of proper projective similitudes ${\bf PSim}^+(A, \s)$ of 
an algebra with involution $(A,\s)$.
We will mainly focus on groups of Dynkin type $\mathrm{D}$, corresponding to the case where $\s$ is an orthogonal involution on the central simple $K$-algebra $A$ of even degree.

In the sequel, let $K$ be a field of characteristic different from $2$. 
In \cite[Theorem 1]{Mer96}, A.S.~Merkurjev identified the obstruction to $R$-triviality of ${\bf PSim}^+(A, \s)$ for 
a $K$-algebra with involution $(A,\s)$, establishing  a natural isomorphism 
\[
{\bf PSim}^+(A, \s)(K)/R \,\,\stackrel{\simeq}\longrightarrow\,\, \G^+(A,\s)/\sq{K} \Hyp(A, \s),
\]
where $\sq{K}$ is the subgroup of squares of the multiplicative group $\mg{K}$, $\G^+(A, \s)$ is the group of multipliers of proper similitudes of $(A, \s)$ and $\Hyp(A, \s)$ is the subgroup generated by norms from finite extensions where $(A, \s)$ becomes hyperbolic; see \Cref{Merk-crit}. 

Assume now that $A$ has even degree and $\s$ is orthogonal with nontrivial discriminant and that the index of the even Clifford algebra $\Cl(A, \s)$ is at least $4$. Under these conditions, Merkurjev proved in \cite[Theorem 2, Cor.]{Mer96} that ${\bf PSim}^+(A, \s)$ is never stably rational by showing that there always exists a field extension $E/K$ such that ${\bf PSim}^+(A,\s)(E)/R\neq\{1\}$.
His construction is explicit and uses an iteration of function field extensions, piling up to an extension of  transcendence degree  $\frac{3}{2}\deg A + \ind A - 2$, where $\deg A$ and $\ind A$ are the degree and the index of $A$.
Our primary goal here is to construct non-$R$-trivial points in a field extension $E/K$ of transcendence degree $2$. 
At present, we achieve this when $A$ is split or of degree $6$.
Our construction of such an extension $E/K$ and of a non-$R$-trivial point will  yield a non-surjectivity result, which allows us to show further that, for a certain discrete valuation $v$ on the rational function field in three variables $F=K(X,Y,Z)$, the group of $F$-rational points ${\bf PSim}^+(A, \s)(F)$ is not $v$-adically dense in the group of $F^v$-rational points ${\bf PSim}^+(A, \s)(F^v)$.

\begin{thmI} \label{intro-thm-1}
Let $r\in\nat$, $d\in\mg{K}\setminus\sq{K}$, and let $(A,\s)$ be a $K$-algebra with orthogonal involution with $\deg A=2r$ and $\disc(\s)=d\sq{K}$.
Assume that the Clifford algebra $\Cl(A,\s)$ has index at least $4$ and further that either $r=3$ or $A$ is split.
Then there exists an irreducible polynomial $p\in K[t]$ of degree dividing $2^{r-1}$ such that $K[t]/(p)$ is a multiquadratic extension of $K$ and the following hold: 
\begin{enumerate}[$(1)$]
\item Denoting by $E$ the fraction field of $K[X,Y,Z]/(X^2-dY^2-p(Z))$, the natural map 
\[
{\bf PSim}^+(A,\s)(K)/R\longrightarrow{\bf PSim}^+(A,\s)(E)/R
\] 
is not surjective. 
\item For the $\zz$-valuation $v$  on the rational function field $F=K(X,Y,Z)$ associated to the polynomial $P=X^2-dY^2-p(Z)\in K(X,Y)[Z]$, the image of the natural map \[{\bf PSim}^+(A,\s)(F)\to {\bf PSim}^+(A,\s)(F^v)\] is not $v$-adically dense in ${\bf PSim}^+(A,\s)(F^v)$.
\end{enumerate}
\end{thmI}

As explained in \cite{Bis26}, $(2)$ is a straightforward consequence of $(1)$.
To prove the theorem, we first establish in \Cref{mainThmDensity} that $(1)$ and $(2)$ hold if $p$ is the multiplier of a proper similitude of the involution $\s\otimes \id_E$ on $A\otimes_KE$ and not a norm of $K(\sqrt{d})(Z)/K(Z)$.
It then remains to show that this hypothesis on $p\in K[t]$ can be satisfied.
This is done in \Cref{S:split-constr} separately for the two cases addressed by \Cref{intro-thm-1}, namely in \Cref{T:G/H-deg6-csa} for the case where $A$ has degree $6$ and in \Cref{T:G/H-evenDim-qf} for the case where $A$ is split.

In the final section we apply our construction to a well-known problem concerning norms in a triquadratic field extension. 
For a finite field extension $L/K$, let $\N_{L/K}:L\to K$ denote the norm map and set \[\N_{L/K}^\ast=\N_{L/K}(\mg{L}).\]
Consider $n\in\nat$, $a_1,\dots,a_n\in\mg{K}$, and $M=K(\sqrt{a_1},\dots,\sqrt{a_n})$.
One generally has the inclusion 
\[\sq{K}\cdot\N_{M/K}^\ast\subseteq \bigcap_{i=1}^n\N_{K(\sqrt{a_i})/K}^\ast.\]
For $n=2$, it is well known that equality holds; see e.g.~\cite[Cor.~2.10]{Tig81} or \cite[Lemma 2.1]{PTW12}.
On the other hand, for $n= 3$ the inclusion may be strict, according to \cite[Sect.~5]{STW82} together with \cite[Prop.~3]{Gil97}.
The latter fact plays a crucial role in the construction of examples of central simple algebras of degree $8$ and exponent $2$ that are not decomposable into a tensor product of quaternion algebras.

In \cite[Sect.~5]{STW82}, particular examples where a strict inclusion occurs were constructed in characteristic zero by means of a dyadic valuation.
In \cite[Theorem 5.5]{Siv18}, A.~Sivatski showed 
that, given any $a_1,a_2,a_3\in\mg{K}$ such that $[K(\sqrt{a_1},\sqrt{a_2},\sqrt{a_3}):K]=8$, there exists a field extension $K'/K$ such that 
$[K'(\sqrt{a_1},\sqrt{a_2},\sqrt{a_3}):K']=8$ and 
\[\sq{K'}\N_{K'(\sqrt{a_1},\sqrt{a_2},\sqrt{a_3})/K'}^\ast\subsetneq \N_{K'(\sqrt{a_1})/K'}^\ast\cap \N_{K'(\sqrt{a_2})/K'}^\ast\cap \N_{K'(\sqrt{a_3})/K'}^\ast,\]
and that the quotient of these two groups can be made arbitrarily large.
We will give a variation of Sivatski's result and produce a field extension of transcendence degree $2$ over which the equality of the norm groups fails.

\begin{thmI}[{\Cref{T:Sivatski}}] \label{intro-thm-2}
Let $a,b,c \in \mg{K}$ be such that \[[K(\sqrt{a},\sqrt{b},\sqrt{c}):K] = 8.\]
Let $p(Z)=Z^4-2(a+b)Z^2+(a-b)^2\in K[Z]$ and let $E$ be the fraction field of $K[X,Y,Z]/(X^2-cY^2-p(Z))$.
Then $[E(\sqrt{a},\sqrt{b},\sqrt{c}):E]=8$ and 
\[
p(Z)\,\,\in\,\, \left(\N_{E(\sqrt{a})/E}^\ast\cap \N_{E(\sqrt{b})/E}^\ast\cap \N_{E(\sqrt{c})/E}^\ast\right)\setminus \sq{E}\cdot \N_{E(\sqrt{a},\sqrt{b},\sqrt{c})/E}^\ast.
\]
\end{thmI}

Our proof of \Cref{intro-thm-2} uses the non-$R$-triviality of ${\bf PSim}^+(\vf)$ for  some specific quadratic form $\vf$ of dimension $6$ in order to conclude that the inclusion between these norm groups is strict.
In turn, as highlighted in \cite[Theorem 4]{Gil97}, 
a strict inclusion for the norm groups in some triquadratic extension leads to examples of $8$-dimensional quadratic forms $\vf$ of trivial discriminant (defined over some extension of $K$) for which ${\bf PSim}^+(\vf)$ is not $R$-trivial.
The link between  $R$-triviality and the norm problem for triquadratic extensions therefore deserves to be further explored.

\section{Preliminaries and notation}
\label{S:prelim}

We use standard conventions and basic results from the theory of quadratic forms and central simple algebras with involution. 
Our standard references are \cite{EKM08}, \cite{KMRT98} and \cite{Lam05}.

A \textit{central simple $K$-algebra} is a finite-dimensional $K$-algebra whose center is equal to $K$ and which has no nontrivial two-sided ideals. 
Consider a central simple $K$-algebra $A$. 
We have $\dim_K A = d^2$ for some number $d \in \nat^+$, called the \textit{degree of $A$} and denoted by $\deg A$, and we say that $A$ is \textit{split} if $A\simeq\matr{d}(K)$.
For a field extension $L/K$, we have that $A\otimes_KL$ is a central simple $L$-algebra, which we denote by $A_L$.
The \textit{index of $A$}, denoted by $\ind A$,
is the smallest degree $[L:K]$ of a field extension $L/K$ such that $A_L$ is split.
By a \textit{$K$-involution on $A$}, we mean a $K$-linear anti-automorphism $\s$ of $A$ such that $\s^2 = \id_A$. 
Given a $K$-involution $\s$ on a $K$-algebra $A$ and a field extension $L/K$, we obtain an $L$-involution $\s_L = \s \otimes \id_L$ on $A_L$.

In this article, the term \textit{$K$-algebra with involution} refers to a pair $(A,\s)$ of a central simple $K$-algebra together with a $K$-involution.
An isomorphism of $K$-algebras with involution $(A,\s)\to (A',\s')$ is a $K$-algebra isomorphism $f:A\to A'$ such that $\s'\circ f=f\circ\s$, and if such an isomorphism exists, we write $(A,\s)\simeq (A',\s')$.
An involution $\s$ on a central simple $K$-algebra $A$ is \textit{orthogonal} if there exists a field extension $L/K$ such that $(A_L,\s_L)\simeq (\matr{d}(L),\mathsf{t})$ where $\mathsf{t}$ denotes the matrix transposition in $\matr{d}(L)$.
When there is no risk of confusion, we apply terms to a $K$-algebra with involution $(A,\s)$ which are referring to either $A$ or $\s$.

Let $n\in\nat$.
An \textit{$n$-dimensional quadratic form over $K$} is a homogeneous quadratic polynomial in $K[X_1,\dots,X_n]$ with a fixed number $n$ of variables.
Let $\vf$ be an $n$-dimensional quadratic form over $K$ and recall that we assume throughout that $\car(K)\neq 2$.
Then, letting $X=(X_1,\ldots,X_n)$, we have $\vf(X)=X\alpha X^\mathsf{t}$ for a (unique) symmetric matrix $\alpha\in\mathbb{M}_n(K)$, and we call $\vf$ \emph{regular} if $\alpha$ is invertible.
We call $\vf$ \textit{isotropic} (\textit{over $K$}) if there exists $x\in K^n\setminus\{0\}$ such that $\vf(x)=0$, and \textit{anisotropic} otherwise.
We refer to \cite{Lam05} and \cite{EKM08} for the basic terminology for quadratic forms including the definition of isometry $\simeq$ and of the orthogonal sum $\perp$ of quadratic forms.
For $a_1,\dots,a_n\in\mg{K}$, we denote by $\la a_1,\dots,a_n\ra_K$ the $n$-dimensional quadratic form \[a_1X_1^2+\dots+a_nX_n^2\] over $K$.
For $a\in\mg{K}$, we set $\lla a\rra_K=\la 1,-a\ra_K$ and observe that this is the norm form of the quadratic \'etale extension $L/K$ given by $L=K[t]/(t^2-a)$.
For two elements $a,b\in\mg{K}$, we abbreviate $\lla a,b\rra_K=\la 1,-a,-b,ab\ra_K$, which is equal to the norm form of the $K$-quaternion algebra $(a,b)_K$.
We denote by $\hh_K$ the quadratic form $X_1X_2$ over $K$.
For a quadratic form $\vf$ over $K$ and $m\in\nat$, we denote by $m\times \vf$ the $m$-fold orthogonal sum $\vf\perp\ldots\perp\vf$.
The quadratic form $\vf$ over $K$ is \textit{hyperbolic} if $\vf\simeq m\times \hh_K$ for some $m\in\nat$.

Let $\vf$ be a regular quadratic form over $K$. Set $n=\dim\vf$ and $X=(X_1,\dots,X_n)$.
Let $\alpha\in\matr{n}(K)$ be the symmetric matrix with $\vf=X\alpha X^{\mathsf{t}}$.
The \emph{discriminant of $\vf$} is defined as the  class
$\disc(\vf)\,=\,(-1)^{\frac{n(n-1)}2}\det(\alpha)\sq{K}$ in $\scg{K}$.
On the split central simple $K$-algebra $\matr{n}(K)$, we obtain the orthogonal involution  
\[\ad_\vf:\matr{n}(K)\to\matr{n}(K),\beta\mapsto \alpha^{-1}\beta^{\mathsf{t}}\alpha,\]
which is called the \textit{adjoint involution of $\vf$}.
Any split $K$-algebra with orthogonal involution of degree $n$ is isomorphic to $(\matr{n}(K),\ad_\vf)$ for some regular $n$-dimensional quadratic form over $K$.

Let $(A,\s)$ be a $K$-algebra with orthogonal involution of even degree.
Let $m\in\nat^+$ be such that $\deg A=2m$.
The \textit{discriminant of $\s$}, denoted by $\disc(\s)$, is defined as the square-class $(-1)^m\Nrd_A(a)\sq{K}\in\scg{K}$ for any element $a\in\mg{A}$ with $\s(a)=-a$; see \cite[Sect.~7]{KMRT98}. 
We further denote by $\Cl(A,\s)$ the Clifford algebra of $(A, \s)$, and we refer to \cite[Sect.~8]{KMRT98} for its definition, observing that its center is isomorphic to $K\times K$ if $\s$ has trivial discriminant and to $K(\sqrt{d})$ if $d\in\mg{K}\setminus\sq{K}$ is such that $\disc(\s)=d\sq{K}$.
 The involution $\s$ on $A$ is called \textit{hyperbolic} if there exists an element $e\in A$ such that $e^2=e$ and $e+\s(e)=1$.
These notions extend the corresponding terms for quadratic forms.
If $(A,\s)=(\matr{2m}(K),\ad_\vf)$ for the $2m$-dimensional regular quadratic form $\vf$ over $K$,
then $\disc(\s)=\disc(\vf)$ in $\scg{K}$, $\C(A,\s)$ is the even Clifford algebra $\C_0(\vf)$ of $\vf$, and $\s$ is hyperbolic if and only if $\vf$ is hyperbolic.

A \textit{similitude of $(A, \s)$} is an element $a \in A$ such that $\s(a) \cdot a \in \mg{K}$. 
The similitudes of $(A, \s)$ form a subgroup of $\mg{A}$, denoted $\Sim(A, \s)$. 
For $a \in \Sim(A, \s)$ we set $\mu(a) = \s(a) \cdot a$ and call this scalar the \textit{multiplier of the similitude $a$}. 
This yields a group homomorphism
\[\mu: \Sim(A, \s) \longrightarrow \mg{K}, a \longmapsto \s(a) a.\]

Since $\deg A = 2m$, for any $a \in \Sim(A, \s)$, we have $\Nrd_A(a) = \pm \mu(a)^m$.
We set
\[\Sim^+(A, \s) = \{a \in \Sim(A, \s) \mid \Nrd_A(a) = \mu(a)^m\}.\]
A similitude $a\in\Sim(A,\s)$ is called \textit{proper} if it belongs to $\Sim^+(A,\s)$.
In $\mg{K}$, we obtain the subgroups
\[\G(A,\s) =\mu(\Sim(A,\s))\quad\text{ and }\quad
\G^+(A,\s) =\mu(\Sim^+(A,\s)).\]
We further define the quotient groups 
\[\PSim(A, \s) = \, \Sim(A, \s)/\mg{K}\quad\text{and}\quad
    \PSim^+(A, \s) =  \Sim^+(A, \s)/\mg{K}.
\]
The elements of $\PSim(A,\s)$ are called  \textit{projective similitudes of $(A, \s)$}, and those of $\PSim^+(A,\s)$ are called \textit{proper projective similitudes}.

The above definitions naturally give rise to two group schemes 
${\bf PSim}(A, \s)$ and ${\bf PSim}^+(A, \s)$ that associate to any field extension $L/K$ the groups $\PSim(A_L, \s_L)$ and $\PSim^+(A_L, \s_L)$, respectively.
The group ${\bf PSim}^+(A,\s)$ is the connected component of the identity of ${\bf PSim}(A, \s)$, and it is a classical semisimple adjoint linear algebraic group of Dynkin type $\mathrm{D}$.
We now recall the tools developed by Merkurjev to study the corresponding group of $R$-equivalence classes ${\bf PSim}^+(A,\s)(K)/R$.
We first recall Scharlau's Norm Principle.

\begin{prop}[Scharlau Norm Principle] \label{SNP}
Given a finite field extension $L/K$, we have
\[\N_{L/K}(\G(A_L, \s_L)) \subseteq \G(A, \s) \,\,\text{ and }\,\,\,\N_{L/K}(\G^+(A_L, \s_L)) \subseteq \G^+(A, \s).\]
\end{prop}
\begin{proof}
    See \cite[Prop.~12.21]{KMRT98} for the first inclusion and \cite[Sect.~4.4]{Bha16} for the second one.
\end{proof}

We denote by $\Hyp(A,\s)$ the subgroup of $\mg{K}$ generated by the groups of norms $\N_{L/K}^\ast$ where $L/K$ ranges over the finite field extensions such that $\s_L$ is hyperbolic; as $\car(K)\neq 2$, one may restrict to finite separable extensions $L/K$.
We have $
\sq{K} \cdot \Hyp(A,\s)\subseteq\G^+(A,\s)$, by \Cref{SNP}. 
The corresponding quotient group was identified in \cite{Mer96} as the exact obstruction to $R$-triviality for ${\bf PSim}^+(A,\s)$.

\begin{thm}[Merkurjev]\label{Merk-crit}
The homomorphism $\mu$ induces an isomorphism \vspace{-4mm}
\[\ovl{\mu}:{\bf PSim}^+(A, \s)(K)/R\stackrel{\simeq}\longrightarrow \G^+(A, \s)/\sq{K}\Hyp(A, \s).\]
\end{thm}
\begin{proof}
See \cite[Theorem 1]{Mer96}.
\end{proof}

Given a regular quadratic form $\vf$ of even dimension $2m$ over $K$, we may simply write $\vf$ in the place of $(A,\s)=(\matr{2m}(K),\ad_\vf)$ in all derived notation. We note that 
\[\G(\vf)=\{c \in \mg{K}\mid c\vf \simeq \vf\}.\]
Moreover, since $\vf$ always admits isometries (similitudes of multiplier $1$) of determinant $-1$, we have that $\G(\vf)=\G^+(\vf)$.
We can
thus state the isomorphism of \Cref{Merk-crit} for $\vf$ as
\[{\bf PSim}^+(\vf)(K)/R\stackrel{\simeq}\longrightarrow \G(\vf)/\sq{K}\Hyp(\vf).\]

\section{Valuations and reduced norms}

\label{S:val-rednorm}

Merkurjev's construction in \cite{Mer96} of first examples of $K$-algebras with orthogonal involution $(A,\s)$ such that ${\bf PSim}^+(A,\s)$ is not $R$-trivial crucially relies on constructions involving function fields. 
The most important step is the passage from $K$ to the function field $E$ of the conic $X^2-dY^2-a=0$
where $d\in\mg{K}\setminus\sq{K}$ represents the discriminant of $\s$ and $a\in\mg{K}$ is some element, and the determination of sufficient conditions for $a$ to become over $E$ the multiplier of a proper similitude whose class is not $R$-trivial.
This analysis from \cite[Sect.~2]{Mer96} is also crucial for our results.
This section provides an elementary exposition of this method.

We use some basic valuation theory, for which \cite{EP05} is our main reference.
For a valuation $v$ on $K$, we denote by $vK$ its value group and by $Kv$ its residue field. We call $v$ \textit{discrete} if $vK\simeq \zz$, and we call $v$ a \textit{$\zz$-valuation} if $vK=\zz$.

\begin{lem} \label{conicTechnicalities}
Let $a\in\mg{K}$,  $d\in\mg{K}\setminus\sq{K}$, $L = K(\sqrt{d})$ and let $E$ denote the fraction field of $K[X,Y]/(X^2-dY^2-a)$.
Let $x$ and $y$ denote the residues of $X$ and $Y$ in $E$, respectively, and set $s = x+y\sqrt{d}$. Then $E(\sqrt{d}) = L(s)$, and there exist unique $\zz$-valuations $w$ and $w'$ on $E(\sqrt{d})$  which are trivial on $L$  and such that $w(s)=1$ and $w'(s)=-1$.
Furthermore, $w$ and $w'$ restrict to the same $\zz$-valuation $v$ on $E$, and we have $[Ev:K]=2$.
\end{lem}
\begin{proof}
Set $F = E(\sqrt{d})$.
Then $F/E$ is a quadratic field extension.
Let $\s$ denote its nontrivial automorphism.
Then $\s|_L$ is the nontrivial automorphism of $L/K$.
Since $\frac{1}2(s+\s(s))=x$ and $\frac{1}2(s-\s(s))=y\sqrt{d}$, we have $F=L(x,y)=L(s)$. 
We denote by $w$ the $s$-adic valuation and by $w'$ the degree valuation on $F=L(s)$ with respect to the variable $s$ over $L$.

Note that $s\s(s)=x^2-dy^2=a\in\mg{K}$.
Thus $w(s)+w(\s(s))=w(a)=0$, whereby $w(\s(s))=-1$.
Since $w'$ is the unique $\zz$-valuation on $F$  trivial on $L$ and assigning $s$ the value $-1$, we conclude that $w'=w\circ \s$.

In particular, $w$ and $w'$ restrict to the same valuation on $E$.
Therefore the valuation $w|_E$ has two distinct extensions to  $F$, and by \cite[Theorem 3.3.4]{EP05}, this implies that $wE=wF=\zz$ and $Fw=Ew=L$.
Hence $v=w|_E$ is a $\zz$-valuation on $E$ which is trivial on $K$ and with $Ev=L$, whereby $[Ev:K]=2$.
\end{proof}

\begin{lem} \label{existOfPlace}
Let $a,d\in\mg{K}$ be such that $\lla a,d\rra_K$ is anisotropic.
Let $E$ denote the fraction field of $K[X,Y]/(X^2-dY^2-a)$.
Let $L = K(\sqrt{d})$ and $F = E(\sqrt{d})$.
Let $f \in \mg{F}$ be such that $\N_{F/E}(f)\in a\sq{E}$. Then there exists an $L$-trivial $\zz$-valuation $w'$ on $F$ such that $[Fw':L]\notin 4\zz$ and $w'(f)\notin 2\zz$.
\end{lem}
\begin{proof}
Let $x$ and $y$ be the residues of $X$ and $Y$ modulo $X^2-dY^2-a$, respectively, and $s=x+y\sqrt{d}$.
Then $\N_{F/E}(s)=a$, $E=K(x,y)$ and $F=L(x,y)=L(s)$, as seen at the beginning of the proof of \Cref{conicTechnicalities}.
In view of the hypothesis, we obtain that $\N_{F/E}(sf^{-1})\in\sq{E}$, which by \cite[Chap.~VII, Remark 3.9]{Lam05} implies that $sf^{-1}\in\mg{E}\sq{F}$.
We fix $e\in \mg{E}$ and $h\in\mg{F}$ such that $s =e\cdot f \cdot h^2$. 

Let $w$ denote the unique $\zz$-valuation on $F=L(s)$ which is trivial on $L$ and such that $w(s)=1$.

If $w(f)\notin 2\zz$, then we may choose $w'=w$, observing that $Fw=L$.
Assume now that $w(f)\in 2\zz$.
Since $1=w(s)=w(e)+w(f)+2w(h)$, we conclude that $w(e)\notin 2\zz$.

Let $v_0$ denote the restriction of $w$ to $E$.
It follows by \Cref{conicTechnicalities} that $v_0E=wF=\zz$ and $Ev_0=Fw=L$.
In particular, $v_0(e)=w(e)\notin 2\zz$.
Let $\Omega$ denote the set of all $\zz$-valuations on $E$ that are trivial on $K$.
Set $S=\Omega \setminus \{v_0\}$.
Since $K$ is the constant field of $E/K$, since $Ev_0=L$ and since the degree of any principal divisor is zero, we have 
$$\sum_{v\in S}v(e)[Ev:K]=-v_0(e) [Ev_0:K]=-2v_0(e)\equiv 2\bmod 4\zz\,.$$
For every $v\in\Omega$, since $\lla a,d\rra_K$ is anisotropic, we have $[Ev:K]\in 2\zz$.
We conclude that there exists a valuation $v'\in S$ such that $v'(e)\notin 2\zz$ and $[Ev':K]\equiv 2\bmod 4\zz$.
Let $w'$ be an extension of $v'$ to $F$.
Since $F=E(\sqrt{d})$ and $v'(d)=0$, it follows that $w'F=v'E=\zz$.
Since $v'\neq v_0$ and since the only $\zz$-valuations on $F=L(s)$ which are trivial on $L$ and for which $s$ takes a nonzero value are given by the two extensions of $v_0$, it follows that \[0 = w'(s) = w'(e) + w'(f) + 2 w'(h).\]
Therefore, we have $w'(f)\equiv w'(e)\equiv 1\bmod 2\zz$.
Furthermore, we have that $[Fw':Ev']\leq [F:E]=2$ and
\[2\cdot [Fw':L]=[Fw':K]=[Fw':Ev'][Ev':K].\]
As $[Ev':K]\notin 4\zz$, we conclude that $[Fw':L]\notin 4\zz$.
\end{proof}

Given a central simple $K$-algebra $A$, we denote by $\Nrd_A:A\to K$ its reduced norm form and set 
\[\Nrd_A^\ast=\Nrd_A(\mg{A}).\]
We have the following statement, connecting the values of the reduced norm to the index of a related central simple algebra.

\begin{thm}[Lewis--Tignol]\label{pAdicValofRdN}
    Let $A$ be a central simple $K$-algebra and set $A(t) = A \otimes_K K(t)$. 
    Let $v$ be a $K$-trivial $\zz$-valuation on $K(t)$. Then
\[v\left(\Nrd_{A(t)}^{\, \ast}\right) = \ind A_{K(t)v} \cdot \zz.\]
\end{thm}
\begin{proof}
In view of \cite[Cor.~2.6.4]{GS17}, we may replace $A$ by the unique central $K$-division algebra which is Brauer equivalent to $A$.
In this case, the statement corresponds to \cite[Prop.~7]{LT93}.
\end{proof} 

Using \Cref{pAdicValofRdN}, we now get the following corollary of \Cref{existOfPlace}.

\begin{cor} \label{oddIndexModFour}
Let $a,d\in\mg{K}$ be such that $\lla a,d\rra_K$ is anisotropic.
Let $E$ denote the fraction field of $K[X,Y]/(X^2-dY^2-a)$.
Let $L = K(\sqrt{d})$ and $F = E(\sqrt{d})$.
Let $A$ be a central simple $L$-algebra. 
Assume that
\[a \in \sq{E} \cdot \N_{F/E}\left(\Nrd_{A_F}^{\,\ast}\right).\]
Then there exists an $L$-trivial $\zz$-valuation $w$ on $F$ such that
$[Fw:L]\notin 4\zz$ and $\ind A_{Fw}\notin 2\zz$.
In particular, $\ind A\notin 4\zz$.
\end{cor}
\begin{proof}
Recall that, denoting by $x$ and $y$ respectively the residues of $X$ and $Y$ modulo $X^2-dY^2-a$, and setting 
$s=x+y\sqrt{d}$, we have $F=L(s)$.
We choose $f \in \Nrd_{A_F}^{\,\ast}$ such that $\N_{F/E}(f)\in a\sq{E}$. 
By \Cref{existOfPlace}, there exists an $L$-trivial $\zz$-valuation $w$ on $F$ with $[Fw:L]\notin 4\zz$ and $w(f)\notin 2\zz$.  \Cref{pAdicValofRdN} ensures that
\[w\left(\Nrd_{A_F}^{\,\ast}\right) = \ind A_{Fw} \cdot \zz\,.\]
Therefore $\ind A_{Fw}\notin 2\zz$.
Since $\ind A$ divides $[Fw:L]\cdot\ind A_{Fw}$, we obtain that $\ind A\notin 4\zz$.
\end{proof}

The following statement corresponds to \cite[Lemma 7]{Mer96}.
It plays a crucial role in producing field extensions $E/K$ such that ${\bf PSim}^+(A,\s)(E)/R\neq \{1\}$.

\begin{prop}[Merkurjev]\label{indClifAtMost2}
Let $(A, \s)$ be a $K$-algebra with orthogonal involution of even degree. 
Let $a, d \in \mg{K}$ be such that $\lla a,d\rra_K$ is anisotropic and $\disc(\s)=d\sq{K}$.
Let $E$ be the fraction field of $K[X,Y]/(X^2-dY^2-a)$ and 
assume that $a\in\sq{E}\Hyp(A_E, \s_E)$. 
Then $\ind \Cl(A, \s)\leq 2$.
\end{prop}
\begin{proof}
As $\lla a,d\rra_K$ is anisotropic, we have $d\notin\sq{K}$.
By \cite[Theorem 8.10]{KMRT98}, $C=\Cl(A, \s)$ is a central simple $K(\sqrt{d})$-algebra, and its degree is a $2$-power.
Consequently, $\ind C$ is a $2$-power.
For any field extension $F/K$ such that $\s_F$ is hyperbolic, we have $K(\sqrt{d})\subseteq F$ and $C_{F}$ is split.
Therefore, we have
$\Hyp(A_{L}, \s_{L})\subseteq\N_{L(\sqrt{d})/L}(\Nrd_{C_{L(\sqrt{d})}}^{\,\ast})$ for every field extension $L/K$.
Assume now that
$a\in\sq{E}\Hyp(A_E, \s_E)$.
Then 
\[a\in\sq{E}\N_{E(\sqrt{d})/E}(\Nrd_{C_{E(\sqrt{d})}}^\ast).\] 
We conclude by \Cref{oddIndexModFour}  that $\ind C\notin 4\zz$.
As $\ind C$ is a $2$-power, this shows that $\ind C\leq 2$.
\end{proof}

\section{The main lemma}

In \Cref{intro-thm-1} we consider a $K$-algebra with orthogonal involution $(A,\s)$ of even degree and with $\disc(\s)=d\sq{K}$ for some  $d\in\mg{K}\setminus\sq{K}$ 
and such that the central simple $K(\sqrt{d})$-algebra $\C(A,\s)$ has index at least $4$.
In \Cref{mainThmDensity} below, we reduce the problem of proving \Cref{intro-thm-1} to that of constructing a polynomial $p\in K[t]$ which is not a norm of $K(\sqrt{d})(t)/K(t)$ and which becomes a multiplier of a proper similitude of $(A_E,\s_E)$ over the function field $E$ of some conic defined over $K(t)$.
In the proof of this reduction, \Cref{Merkurjev-extension-lemma} will be used to produce a specific field extension $K'/K$ where 
$\mathbf{PSim}^+(A,\s)(K')/R$ necessarily becomes trivial.

We denote by $\I^3 K$ the third power of the fundamental ideal $\I K$ in the Witt ring of $K$.
For a regular quadratic form $\psi$ over $K$ of dimension at least $3$, we denote by $K(\psi)$ the function field of the projective quadric given by $\psi$ over $K$; see e.g.~\cite[Sect.~22]{EKM08}.

\begin{lem}\label{Merkurjev-extension-lemma}
There exists a field extension $K'/K$ such that $K$ is relatively algebraically closed in $K'$, $\I^3K'=0$ and $D\otimes_KK'$ is a $K'$-division algebra for any finite-dimensional $K$-division algebra $D$.
\end{lem}
\begin{proof}
We construct a tower of fields $(K_i)_{i\in\nat}$ as follows.
For any field extension $L/K$, we define the set of quadratic forms \[\mc{C}_L=\{\lla a,b\rra_L\perp\la -c\ra_L\mid a,b,c\in\mg{L}\}.\]

Consider a field extension $L/K$ and a form $\psi\in\mc{C}_{L}$. By \cite[Chap.~V, Theorem 2.4]{Lam05}, $\C_0(\psi)$ is a central simple $L$-algebra, and as $\psi$ has an even $4$-dimensional subform of trivial discriminant, it follows by \cite[Chap.~V, Theorem 2.5]{Lam05} that $\C_0(\psi)$ contains nontrivial zero divisors. In particular, there exists no ring homomorphism $\C_0(\psi)\to D$ to a division algebra $D$.
Given a finite-dimensional $L$-division algebra $D$, it follows by \cite[Theorem 30.5]{EKM08} that $D_{L(\psi)}$ is a finite-dimensional $L(\psi)$-division algebra.
Furthermore, since $L(\psi)/L$ is the function field of a smooth quadric, $L$ is relatively algebraically closed in $L(\psi)$.

We now set $K_0=K$ and, for $i\in\nat$, we let $K_{i+1}$ denote the free compositum over $K_i$ of all function fields $K_i(\psi)$ with $\psi\in\mc{C}_{K_i}$.
We set $K'=\bigcup_{i\in\nat} K_i$.
Then $\lla a,b\rra_{K'}$ represents $c$ for any $a,b,c\in\mg{K'}$. Therefore $\I^3K'=0$.
Finally, it follows from the construction and the above observations that $K'$ has the desired properties.
\end{proof}

\begin{lem}\label{mainThmDensity}
Let $(A,\s)$ be a $K$-algebra with orthogonal involution of even degree, nontrivial discriminant, and with $\ind\Cl(A,\s) \geq 4$. 
Let $d\in\mg{K}$ be such that $\disc(\s)=d\sq{K}$ and $p \in K[t]$ irreducible such that $\lla p,d\rra_{K(t)}$ is anisotropic. 
Let $E$ denote the fraction field of $K(t)[X,Y]/(X^2-dY^2-p)$.
Suppose that $p \in \G^+(A_E,\s_E)$.
Then the following hold:
\begin{enumerate}[$(1)$]
\item The natural map \[{\bf PSim}^+(A, \s)(K)/R\to{\bf PSim}^+(A, \s)(E)/R\] is not surjective. 
More precisely, there exists $\zeta\in{\bf PSim}^+(A, \s)(E)$ represented by a proper similitude with multiplier $p$, and no such $\zeta$ is $R$-equivalent to any element in the image of ${\bf PSim}^+(A, \s)(K)$.
\item Denoting by $v$ the unique $\zz$-valuation on $F=K(X,Y,Z)$ which is trivial on $K(X,Y)$ and such that $v(X^2-dY^2-p(Z))=1$, the image of the natural map 
\[{\bf PSim}^+(A,\s)(F)\to{\bf PSim}^+(A,\s)(F^v)\] is not dense in ${\bf PSim}^+(A,\s)(F^v)$.
More precisely, there exists an element $\xi\in {\bf PSim}^+(A,\s)(F^v)$ represented by a proper similitude with multiplier $p$, and any such $\xi$ lies outside the $v$-adic closure of the image of ${\bf PSim}^+(A,\s)(F)$. 
\end{enumerate}
\end{lem}

\begin{proof}
We denote by $\mc{G}$ the algebraic group ${\bf PSim}^+(A,\s)$ over $K$.
For field extensions $M/L/K$ and $\zeta\in \mc{G}(L)$, we write $\zeta_M$ for the image of $\zeta$ in $\mc{G}(M)$ under the natural homomorphism $\mc{G}(L)\to\mc{G}(M)$.

By \Cref{Merk-crit}, for every field extension $L/K$, we have the isomorphism 
\[\ovl{\mu}_L:\mc{G}(L)/R\to\G^+(A_L, \s_L)/\sq{L}\Hyp(A_L, \s_L).\]

$(1)$ 
By \Cref{Merkurjev-extension-lemma} applied to $K(t)$, there exists a field extension $K'/K(t)$ such that $\I^3 K'=0$, $K(t)$ is relatively algebraically closed in $K'$ and, for every finite-dimensional $K(t)$-division algebra $D$, $D\otimes_{K(t)}K'$ is a division algebra. 
This implies in particular that\[\ind \Cl(A_{K'},\s_{K'})=\ind\Cl(A_{K(t)},\s_{K(t)})=\ind\Cl(A,\s)\geq 4.\]
Since $\lla p,d\rra_{K(t)}$ is anisotropic, the $K(t)$-quaternion algebra $(p,d)_{K(t)}$ is a division algebra. 
According to the properties of $K'/K(t)$, then  $(p,d)_{K'}$ is a division algebra, whereby $\lla p,d\rra_{K'}$ is anisotropic.

We denote by $E'$ the fraction field of $K'[X,Y]/(X^2-dY^2-p)$ and obtain a natural diagram of field extensions
\[
\begin{tikzpicture}[>=latex]
\node (K) {$K(t)$};
\node[above=of K] (E) {$E$};
\node[right=3cm of K, yshift=8mm] (Kp) {$K'$};
\node[above=of Kp] (Ep) {$E'$};

\draw[->] (K) -- (E);
\draw[->] (E) -- (Ep);
\draw[->] (K) -- (Kp);
\draw[->] (Kp) -- (Ep);
\end{tikzpicture}
\]

According to \cite[Theorem~3.3]{KP08}, since $\I^3K'=0$, we have the equality
$\G^+(A_{K'}, \s_{K'})=\Hyp(A_{K'}, \s_{K'})$.
It follows by \Cref{Merk-crit} that $\mc{G}(K')/R=\{1\}$.
Since $K\subseteq K(t)\subseteq K'\subseteq E'$, it follows that any element of $\mc{G}(K)$ becomes $R$-trivial in $\mc{G}(K')$, thus also in $\mc{G}(E')$.

By the hypothesis, we have $p\in\G^+(A_E, \s_E)$, so there exists a proper similitude $f\in\Sim^+(A_E, \s_E)$ with $\mu(f)=p$.
Consider $\zeta=f\mg{E}\in\mc{G}(E)$ for any such $f$.
By applying \Cref{indClifAtMost2} over $K'$, we obtain that $p\notin\sq{E'}\Hyp(A_{E'}, \s_{E'})$.
Hence the $R$-equivalence class of $\zeta_{E'}\in\mc{G}(E')$ has a nontrivial image under $\ovl{\mu}_{E'}$.
Hence $\zeta_{E'}$ is not $R$-trivial in $\mc{G}(E')$. In particular, $\zeta_{E'}$ is not $R$-equivalent to any element in the image of $\mc{G}(K)\to \mc{G}(E')$.
We conclude that $\zeta\in\mc{G}(E)$ is not $R$-equivalent to any element in the image of $\mc{G}(K)\to\mc{G}(E)$.

$(2)$ We set $P=X^2-dY^2-p(Z)\in K[X,Y,Z]$.
Since $K(X,Y)[Z]/(P)$ is $K$-isomorphic to $E$, the polynomial $P$ is irreducible in $K(X,Y)[Z]$, and it induces a $\zz$-valuation $v$ on $F=K(X,Y,Z)$ trivial on $K(X,Y)$ with $v(P)=1$ and whose residue field $Fv$ is $K$-isomorphic to $E$.
The extension $E/K(X,Y)$ embeds uniquely into the completion $F^v$, and we have $F^v=E(\!(P)\!)$.
It follows by \cite[Cor.~0.3]{Gil04} that  
the induced map $\mc{G}(E)/R\to\mc{G}(F^v)/R$ is injective.
By $(1)$, there exists some proper projective similitude $\zeta\in\mc{G}(E)$ which is given by $\zeta=f\mg{E}$ for some $f\in\Sim^+(A_E,\s_E)$ with $\mu(f)=p$ and such that $\zeta$ is not $R$-equivalent to any projective similitude in the image of $\mc{G}(K)\to\mc{G}(E)$.

It follows that $\zeta_{F^v}$ is not $R$-equivalent over $F^v$ to any element in the image of $\mc{G}(K)\to\mc{G}(F^v)$.
By \cite[Chap.~6, Prop.~2]{Vos98}, since $F/K$ is purely transcendental, the natural map
$\mc{G}(K)/R\to\mc{G}(F)/R$ is an isomorphism. 
Consequently, $\zeta_{F^v}$ is not $R$-equivalent over $F^v$ to any element in the image of $\mc{G}(F)\to \mc{G}(F^v)$.
By \cite[Lemma 10]{Bis26}, the $R$-equivalence classes in $\mc{G}(F^v)$ are open in the $v$-adic topology. 
We conclude that $\zeta_{F^v}$ does not belong to the $v$-adic closure of the image of $\mc{G}(F)\to\mc{G}(F^v)$.
Furthermore, any $\xi\in\mc{G}(F^v)$ represented by a proper similitude with multiplier $p$ is $R$-equivalent to $\zeta_{F^v}$, by \Cref{Merk-crit}, so the same conclusion holds for $\xi$ in the place of $\zeta_{F^v}$.
\end{proof}

%%%%%%%%%%%%%%%%%%%%%%%%%%%%%%%%%%%%%%%%%%%%%%%%%%%%%%%%%%%%%%%%%%%%
\section{Construction of the polynomial}
\label{S:split-constr}

In this section we complete the proof of \Cref{intro-thm-1}.
Consider a $K$-algebra with orthogonal involution $(A,\s)$ of even degree, of nontrivial discriminant, and with $\ind\C(A,\s)\geq 4$.
\Cref{mainThmDensity} already reduces the proof of \Cref{intro-thm-1} to establishing the existence of a polynomial in $ K[t]$ with specific properties.
We will now construct such a polynomial in each of the two cases addressed by \Cref{intro-thm-1}. 
In \Cref{T:G/H-deg6-csa} this is achieved in the case where $\deg A=6$, and in \Cref{T:G/H-evenDim-qf} in the case where $A$ is split.

We begin with a general elementary observation regarding the norm of a minimal polynomial.

\begin{lem}\label{fAsNorm}
    Let $L/K$ be a finite separable field extension.
    Let $\alpha\in L$ be such that $L = K(\alpha)$ and let $f$ be the minimal polynomial of $\alpha$ over $K$. Then 
    \[f(X) = \N_{L(X)/K(X)}(X-\alpha).\]
\end{lem}
\begin{proof} Let $n = [L:K]$ and let $M$ denote the splitting field of $f$ over $L$. Let $\sigma_1, \ldots, \sigma_n:L\to M$ be the distinct $K$-embeddings of $L$ into $M$.
For $1\leq i\leq n$, $\s_i$ extends to a $K(X)$-embedding $\wt{\s}_i:L(X)\to M(X)$ such that $\wt{\s}_i(X)=X$.
We obtain that 
\[\N_{L(X)/K(X)}(X-\alpha) = \prod_{i=1}^n \wt{\s}_i(X-\alpha) = \prod_{i=1}^n (X-\sigma_i(\alpha)) = f(X).\qedhere\]
\end{proof}

We first deal with the case where $A$ is assumed to be of degree $6$.

\begin{lem} \label{boxPlusWithoutBoxPlus}
Let $Q$ be a $K$-quaternion algebra. 
Let $(A,\s)$ be a $K$-algebra with orthogonal involution with $\deg A=6$ and such that $A$ is Brauer equivalent to $Q$. 
Then there exist elements $a,b,c\in\mg{K}$ and orthogonal involutions $\gamma$ on $Q$ and $\tau$ on $\mathbb{M}_2(Q)$ such that $\gamma_{K(\sqrt{c})}$,
$\tau_{K(\sqrt{a},\sqrt{b})}$, $\s_{K(\sqrt{a},\sqrt{b},\sqrt{c})}$ are hyperbolic, $\disc(\s)=abc\sq{K}$ and, for every field extension $K'/K$, we have
\[\G(\matr{2}(Q_{K'}),\tau_{K'})\cap\G(Q_{K'},\gamma_{K'})\subseteq \G(A_{K'},\s_{K'})\,.\]
\end{lem}
\begin{proof}
Assume first that $A$ is split.
Then $(A,\s)\simeq (\matr{6}(K),\ad_\vf)$ for a $6$-dimensional quadratic form $\vf$ over $K$.
Choose $a_1,\dots,a_6\in\mg{K}$ such that $\vf\simeq \la a_1,\dots,a_6\ra_K$.
Since $A$ is split, so is $Q$. We identify $Q$ with $\matr{2}(K)$ and $\matr{2}(Q)$ with $\matr{4}(K)$.
Let $\tau=\ad_{\la a_1,\dots,a_4\ra_K}$ on $\matr{2}(Q)$ and $\gamma=\ad_{\la a_5,a_6\ra_K}$ on $Q$.
Then one easily checks that the $K$-quaternion algebra $Q$, the involutions $\gamma$ and $\tau$ defined on $Q$ and $\matr{2}(Q)$, respectively, and the elements $a=-a_1a_2$, $b=-a_3a_4$ and $c=-a_5a_6$ of $\mg{K}$ have the right properties.

Assume now that $A$ is not split.
Since $A$ carries an orthogonal involution and $\deg A=6$, it follows that $\ind A=2$.
Hence $Q$ is a division algebra.
We denote by $\can_Q$ the canonical involution of $Q$.
We may identify $A$ with $\matr{3}(Q)$.
By \cite[Theorem 4.2]{KMRT98}, $\s$ is the adjoint involution $\ad_h$ of some skew-hermitian form $h$ with respect to $\can_Q$ defined on the $Q$-right vector space $Q^3$.
There exist $\alpha_1,\alpha_2,\alpha_3\in Q\setminus K$ with $\alpha_1^2,\alpha_2^2,\alpha_3^2\in\mg{K}$ and such that $h\simeq \la \alpha_1,\alpha_2,\alpha_3\ra$.
On $\matr{2}(Q)$, we consider the adjoint involution $\tau=\ad_{\la \alpha_1,\alpha_2
\ra}$ of the skew-hermitian form $\la \alpha_1,\alpha_2\ra$ over $(Q,\can_Q)$. 
Let further $\gamma=\ad_{\la \alpha_3\ra}$, the adjoint involution of $\la \alpha_3\ra$, defined on $\matr{1}(Q)=Q$. 
For $1\leq i\leq 3$, we have $\disc(\ad_{\la \alpha_i\ra})=\alpha_i^2\sq{K}$.
For $a=\alpha_1^2$, $b=\alpha_2^2$ and $c=\alpha_3^2$, we obtain that $a,b,c\in\mg{K}$ and the desired properties are satisfied.
\end{proof}

\begin{thm}\label{T:G/H-deg6-csa}
Let $(A,\s)$ be a $K$-algebra with orthogonal involution of degree $6$.
Assume that $\Cl(A,\s)$ is a division algebra. 
Let $d\in\mg{K}$ be such that  $\disc(\s)=d\sq{K}$. 
Then there exist $a,b\in\mg{K}$ such that the polynomial $p=t^4-2(a+b)t^2+(a-b)^2\in K[t]$ is irreducible, $\lla p,d\rra_{K(t)}$ is anisotropic and,  denoting by $E$ the fraction field of $K[X,Y,Z]/(X^2-dY^2-p(Z))$, we have \[p\in \G^+(A_E,\s_E)\setminus \sq{E}\Hyp(A_E,\s_E).\]
\end{thm}
\begin{proof}
    Let $L$ be the center of $\Cl(A,\s)$. Since $A$ carries a $K$-linear involution, we have that $A\otimes_K A$ is split. 
    It follows that $\ind A$ is a $2$-power dividing $\deg A=6$, whereby $\ind A \in \{1, 2\}$. Hence $A$ is Brauer equivalent to a $K$-quaternion algebra $Q$ and we can apply \Cref{boxPlusWithoutBoxPlus} to obtain orthogonal involutions $\gamma$ on $Q$ and $\tau$ on $B = \matr{2}(Q)$ as well as $a, b, c \in \mg{K}$ such that $\tau_{K(\sqrt{a},\sqrt{b})}$, $\gamma_{K(\sqrt{c})}$ and $\s_{K(\sqrt{a},\sqrt{b},\sqrt{c})}$ are hyperbolic, $\disc(\s)=abc\sq{K}$ 
    and \[\G(\matr{2}(Q_{K'}),\tau_{K'})\cap\G(Q_{K'},\gamma_{K'})\subseteq \G(A_{K'},\s_{K'})\] holds for every field extension $K'/K$.
Then $d \sq{K} =\disc(\s)= abc \sq{K}$, whereby $L=K(\sqrt{abc})$.
Let $p=t^4-2(a+b)t^2+(a-b)^2$ and $M=K(\sqrt{a},\sqrt{b})$.
Then $p$ is the minimal polynomial of $\sqrt{a}+\sqrt{b}$ over $K$.
In particular, $p$ is irreducible in $K[t]$ and $M\simeq K[t]/(p)$.
Moreover, $d\notin\sq{M}$, whereby $\lla p,d\rra_{K(t)}$ is anisotropic.

Let $C=\Cl(A,\s)$, and note that this is a central $L$-division algebra.
Since $\ind C =4>2$, it follows by \Cref{indClifAtMost2} that $p \notin \sq{E} \Hyp(A_E, \s_E)$.
It remains to show that $p\in\G^+(A_E,\s_E)$.
Note that 
\[\Cl(A_L,\s_L)\simeq \Cl(A,\s)\otimes_K L\simeq C\times C.\]
Since $\s_{K(\sqrt{a},\sqrt{b},\sqrt{c})}$ is hyperbolic, it follows that $C_{L(\sqrt{a},\sqrt{b})}$ is split.
Since $\ind C=4$ and $[L:K]=2$, we conclude that $[L(\sqrt{a},\sqrt{b}):L]=4$ and $[K(\sqrt{a},\sqrt{b},\sqrt{c}):K]=8$.

By \Cref{fAsNorm}, we have $p(t) = \N_{M(t)/K(t)}(t-\sqrt{a}-\sqrt{b})$.
Since $\tau_{M(t)}$ is hyperbolic,
we obtain that \[p \in \N_{M(t)/K(t)}^\ast\subseteq \Hyp(\matr{2}(Q_{K(t)}), \tau_{K(t)})\subseteq \G(\matr{2}(Q_{K(t)}), \tau_{K(t)}).\]
Since $p\in \N_{M(t)/K(t)}^\ast\subseteq\N_{E(\sqrt{a},\sqrt{b})/E}^\ast\subseteq \N_{E(\sqrt{ab})/E}^\ast$, we have that $\lla p,ab\rra_E$ is hyperbolic.
Hence the $E$-quaternion algebra $(p,ab)_E$ is split.
Moreover, $(p,d)_E$ is split, by the construction of $E$.
Using that $abcd\in\sq{K}\subseteq\sq{E}$, we conclude that $(p,c)_E$ is split, whereby $\lla p,c\rra_E$ is hyperbolic.
Since $\gamma_{E(\sqrt{c})}$ is hyperbolic, we conclude that 
\[p \in \N_{E(\sqrt{c})/E}^\ast\subseteq \Hyp(Q_{E}, \gamma_{E})\subseteq \G(Q_{E}, \gamma_{E}).\]
We now have that
\[p\in \G(\matr{2}(Q_{E}),\tau_{E})\cap\G(Q_{E},\gamma_{E})\subseteq \G(A_{E},\s_{E}).\]
Furthermore, since the $E$-quaternion algebra $(p,d)_E$ is split, we conclude by \cite[Theorem A]{MT95} that $p \in \G^+(A_E, \s_E)$.
\end{proof}

Together with \Cref{mainThmDensity}, this completes the proof of \Cref{intro-thm-1} in the case where $\deg A=6$.
It remains to treat the case where $A$ is split of arbitrary even degree. 
In this case, the orthogonal involution $\s$ on $A$ is adjoint to some even-dimensional regular quadratic form.

\begin{lem} \label{critLyingInGorH}
Let  $d\in\mg{K}\setminus\sq{K}$ and $\vf$ an even-dimensional regular quadratic form over $K$ with $\disc(\vf)=d\sq{K}$.
Let $M/K$ be a finite separable field extension with $d\notin\sq{M}$, $\xi\in M$ such that $M=K(\xi)$, and let $p \in K[t]$ be the minimal polynomial of $\xi$ over $K$. 
Let $E$ denote the fraction field of $K[X,Y,Z]/(X^2-dY^2-p(Z))$.
If $\vf$ is Witt equivalent to $ \psi\perp \vartheta$ for two quadratic forms $\psi$ and $\vartheta$ over $K$ such that $\psi_M$ is hyperbolic and $\vartheta_{K(\sqrt{d})}$ is hyperbolic, then $p\in\G(\vf_{E})$.
\end{lem}
\begin{proof}
Assume that $\vf$ is Witt equivalent to $\psi \perp \vartheta$ for two quadratic forms $\psi$ and $\vartheta$ over $K$.
In particular $\G(\psi_L)\cap\G(\vartheta_L)\subseteq\G(\psi_L\perp\vartheta_L)=\G(\vf_L)$ for any field extension $L/K$. 
Assume now further that $\psi_M$ and $\vartheta_{K(\sqrt{d})}$ are  hyperbolic.
By \Cref{fAsNorm}, we have \[p = \N_{M(t)/K(t)}(t- \xi),\]
and since $\psi_{M(t)}$ is hyperbolic, 
we conclude that \[p\in\Hyp(\psi_{K(t)})
\subseteq\G(\psi_{K(t)}).\]
By the construction of $E$, we have $p\in\N_{E(\sqrt{d})/E}^\ast$, and since $\vartheta_{E(\sqrt{d})}$ is hyperbolic, it follows that $p\in\Hyp(\vartheta_E)\subseteq\G(\vartheta_E)$.
Hence \[p\in\G(\psi_E)\cap\G(\vartheta_E)\subseteq\G(\vf_E).\qedhere\]
\end{proof}

\begin{lem}\label{multquatsplit-lemma}
Let $d\in\mg{K}\setminus\sq{K}$ and $r\in\nat\setminus\{0\}$.
Let $\vf$ be a regular $2r$-dimensional quadratic form over $K$ with $\disc(\vf)=d\sq{K}$.
Then there exist quadratic forms $\psi$ and $\vartheta$ over $K$  
such that $\vf$ is Witt equivalent to $\psi\perp \vartheta$ and a monic irreducible polynomial $p\in K[t]$ of degree dividing $2^{r-1}$ for which $M=K[t]/(p)$ is a multiquadratic extension of $K$
such that 
$\psi_M$ and $\vartheta_{K(\sqrt{d})}$ are hyperbolic and $d\notin\sq{M}$.
Furthermore, given any such $p \in K[t]$,  denoting by $E$ the fraction field of $K[X,Y,Z]/(X^2-dY^2-p(Z))$, one has $p \in \G(\vf_E)$.
\end{lem}
\begin{proof}
Choose $b_1,c_1,\dots,b_r,c_r\in\mg{K}$ such that \[\vf\simeq b_1\lla c_1\rra_K\perp\ldots\perp b_r\lla c_r\rra_K.\]
Let $G$ denote the subgroup of $\scg{K}$ generated by the square-classes $c_1\sq{K},\dots,c_r\sq{K}$.
Note that $G$ contains $d\sq{K}$.
Since $d\notin\sq{K}$, there exists an index-$2$ subgroup $H$ of $G$ such that $d\sq{K}\notin H$.
For $1\leq i\leq r$, we pick $c_i'\in\{c_i,c_id\}$ such that $c_i'\sq{K}\in H$.
Note that $H$ is generated by $c_1'\sq{K},\dots,c_r'\sq{K}$.
We set $M=K(\sqrt{c_1'},\dots,\sqrt{c_r'})$ and obtain that
\[H=\{c\sq{K}\mid c\in\mg{K}\cap\sq{M}\}\,\,\text{ and }\,\,[M:K]=|H|=\hbox{$\frac{1}2$}|G|\leq 2^{r-1}.\]
Furthermore, $d\notin \sq{M}$.
Set 
\begin{eqnarray*}
    \psi & = & b_1\lla c_1'\rra_K\perp\ldots\perp b_r\lla c_r'\rra_K\,\,\text{ and }\\
    \vartheta & = & b_1\la c_1',-c_1\ra_K\perp\ldots\perp b_r\la c_r',-c_r\ra_K.
\end{eqnarray*}
Then over $K$ the quadratic forms $\vf$ and $\psi\perp\vartheta$ are Witt equivalent, and furthermore, $\psi_M$ and $\vartheta_{K(\sqrt{d})}$ are hyperbolic. 

Since $M/K$ is a multiquadratic extension and $\car(K)\neq 2$, $M/K$ is separable, and we obtain that $M\simeq K[t]/(p)$ for a monic irreducible polynomial $p\in K[t]$.
The final claim of the statement now follows from \Cref{critLyingInGorH}.
\end{proof}

Recall that for a regular quadratic form $\vf$ over $K$ with $\dim(\vf)=2n$, its even Clifford algebra $\C_0(\vf)$ is isomorphic to $\C(\matr{2n}(K),\ad_\vf)$.

\begin{thm}\label{T:G/H-evenDim-qf}
Let $r\in\nat$, $d\in\mg{K}\setminus\sq{K}$, and let $\vf$ be a regular quadratic form over $K$ such that $\dim(\vf)=2r$, $\disc(\vf)=d\sq{K}$ and $\ind \C_0(\vf)\geq 4$.
Then there exists a monic irreducible polynomial $p\in K[t]$ of degree dividing $2^{r-1}$ such that $\lla p,d \rra_{K(t)}$ is anisotropic and, for the fraction field $E$ of $K[X,Y,Z]/(X^2-dY^2-p(Z))$, we have  \[p\in \G(\vf_E)\setminus \sq{E}\Hyp(\vf_E).\]
\end{thm}
\begin{proof}
By \Cref{multquatsplit-lemma}, one obtains a monic irreducible polynomial $p \in K[t]$ such that $p \in \G(\vf_E)$ and $M=K[t]/(p)$ is a multiquadratic field extension of $K$ with $d\notin\sq{M}$.
It follows that $\lla p(Z),d\rra_{K(Z)}$ is an\-isotropic.
We conclude by \Cref{indClifAtMost2} that $p\notin \sq{E}\Hyp(\vf_E)$.
\end{proof}

Together with \Cref{mainThmDensity}, \Cref{T:G/H-evenDim-qf} now establishes \Cref{intro-thm-1} in the case where $A$ is split.

%%%%%%%%%%%%%%%%%%%%%%%%%%%%%%%%%%%%%%%%%%%%%%%%%%%%%%%%%%%%
\section{Norms in triquadratic extensions}
\label{S:triquat-norms}

As a consequence of our construction, we obtain new counterexamples regarding a well-studied problem on the intersection of norm groups in triquadratic extensions.
Recall that $K$ is a field of characteristic different from $2$.
It was shown in \cite[Theorem 5.5]{Siv18} that, given $a,b,c\in\mg{K}$ such that  $[K(\sqrt{a},\sqrt{b},\sqrt{c}):K]=8$, there always exists a field extension $K'/K$ such that, for $M=K'(\sqrt{a},\sqrt{b},\sqrt{c})$, we have $[M:K']=8$ 
and 
\[\frac{\N_{K'(\sqrt{a})/K'}^\ast\cap \N_{K'(\sqrt{b})/K'}^\ast\cap \N_{K'(\sqrt{c})/K'}^\ast}{\sq{K'}\N_{M/K'}^\ast}\]
is nontrivial.
Here, we retrieve this by an explicit construction.

\begin{thm}\label{T:Sivatski}
    Let $a, b, c \in \mg{K}$ be such that $[K(\sqrt{a},\sqrt{b},\sqrt{c}):K] = 8$. 
    Set $p=t^4-2(a+b)t^2+(a-b)^2\in K[t]$ and let $E$ denote the fraction field of $K[X,Y,Z]/(X^2-cY^2-p(Z))$.
Then $[E(\sqrt{a},\sqrt{b},\sqrt{c}):E]=8$ and 
\[p(Z)\,\,\in\,\, \left(\N_{E(\sqrt{a})/E}^\ast\cap \N_{E(\sqrt{b})/E}^\ast\cap \N_{E(\sqrt{c})/E}^\ast\right)\setminus \sq{E}\cdot \N_{E(\sqrt{a},\sqrt{b},\sqrt{c})/E}^\ast \,.\]
\end{thm}
\begin{proof}
Set $M=K(\sqrt{a},\sqrt{b})$.
The hypotheses imply that $[M:K]=4$ and $M=K(\sqrt{a}+\sqrt{b})$. The minimal polynomial of $\sqrt{a}+\sqrt{b}$ over $K$ is given by $p\in K[t]$, whereby $M\simeq K[t]/(p)$. 
By \Cref{fAsNorm},
\[p(Z)=\N_{M(Z)/K(Z)}(Z-\sqrt{a}-\sqrt{b})\in\N_{M(Z)/K(Z)}^\ast \, ,\]
whereby in particular 
\[p(Z)\in\N_{K(\sqrt{a})(Z)/K(Z)}^\ast\cap\N_{K(\sqrt{b})(Z)/K(Z)}^\ast \, .\]
The construction of $E$ implies that $K$ is relatively algebraically closed in $E$ and that $p(Z)\in\N_{E(\sqrt{c})/E}^\ast$.
We obtain that
$[E(\sqrt{a},\sqrt{b},\sqrt{c}):E]=8$ and 
\[p(Z)\in\N_{E(\sqrt{ a})/E}^\ast\cap \N_{E(\sqrt{b})/E}^\ast\cap \N_{E(\sqrt{c})/E}^\ast \, .\]

It remains to show that $p(Z)\notin \sq{E}\cdot \N_{E(\sqrt{a},\sqrt{b},\sqrt{c})/E}^\ast$.
We consider the fields $L=K(\sqrt{c})$, 
$K' = K(\!(t_1)\!)(\!(t_2)\!)$ and $L'=L(\!(t_1)\!)(\!(t_2)\!)$ and the quadratic form 
\[\eta = \la 1, -bc,- t_1,at_1,- t_2,abt_2\ra_{K'}.\]
Using \cite[Chap.~VI, Theorem 1.4]{Lam05} twice, we see that $\eta_{L'}$ is anisotropic.

Let $C=\C_0(\eta)$, the even Clifford algebra of $\eta$, and recall that it can be identified with $\C(\matr{6}(K'),\ad_{\eta})$.
Since $\disc(\eta)=c\sq{K'}\neq \sq{K'}$, we have that $C$ is a central simple $L'$-algebra, and we have $L'$-algebra isomorphisms  \[\C_0(\eta_{L'})\simeq C\otimes_{K'}L'\simeq C\times C.\]
Since $\eta_{L'}$ is an anisotropic $6$-dimensional form of trivial discriminant, by
\cite[Theorem 16.5]{KMRT98}, $C$ is a central $L'$-division algebra. 
It follows that $C_{L'(Z)}$ is a central $L'(Z)$-division algebra.
Note further that $\lla p,c \rra_{K'(Z)}$ is anisotropic.

Set $M'=M(\!(t_1)\!)(\!(t_2)\!)$. 
Then $M'=K'(\sqrt{\vphantom{b}a}+\sqrt{b})\simeq K'[t]/(p)$.
Let $E'$ be the fraction field of $K'[X,Y,Z]/(X^2-cY^2-p(Z))$.
We conclude by \Cref{indClifAtMost2} that $p(Z)\notin\sq{E'}\Hyp(\eta_{E'})$.
Note that $\eta_{E'(\sqrt{\vphantom{b}a},\sqrt{b},\sqrt{\vphantom{b}c})}$ is hyperbolic. Hence $\ad_{\eta_{E'(\sqrt{\vphantom{b}a},\sqrt{b},\sqrt{\vphantom{b}c})}}$ is hyperbolic, whereby $\N_{E'(\sqrt{\vphantom{b}a},\sqrt{b},\sqrt{\vphantom{b}c})/E'}^\ast\subseteq \Hyp(\eta_{E'})$.
Note that $E$ embeds naturally into $E'$ in such a way that $E'/E$ is linearly disjoint from $E(\sqrt{a},\sqrt{b},\sqrt{c})/E$, whereby the norm map 
$\N_{E'(\sqrt{a},\sqrt{b},\sqrt{c})/E'}$ extends $\N_{E(\sqrt{a},\sqrt{b},\sqrt{c})/E}$. 
We conclude that 
$p(Z)\notin \sq{E}\N_{E(\sqrt{\vphantom{b}a},\sqrt{b},\sqrt{\vphantom{b}c})/E}^\ast$.
\end{proof}

\section*{Declarations}

\subsection*{Data accessibility statement}
The  article describes entirely theoretical research.
All new data supporting the findings presented in this article are included in the manuscript.

\subsection*{Conflict of interest statement} The authors declare that there is no conflict of interest.

\subsection*{AI usage statement}
The authors declare that they used AI tools (\emph{Google Gemini}, \emph{Claude}) during the finalization process for this article to identify inconsistencies and improve readability.

\bibliographystyle{plain}

\end{document}